\documentclass[preprint]{isipta2027}
\usepackage{graphicx}
\usepackage{tikz}
\usetikzlibrary{arrows.meta,positioning,calc}
\newcommand{\R}{\mathbb R}
\newcommand{\Q}{\mathcal Q}
\newcommand{\M}{\mathcal M}
\newcommand{\K}{\mathcal K}
\newcommand{\E}{\mathbb E}
\newcommand{\Prob}{\mathcal P}
\newcommand{\TV}{\operatorname{TV}}
\newcommand{\supp}{\operatorname{supp}}
\newcommand{\RH}{\mathrm{RH}}
\newcommand{\Unif}{\operatorname{Unif}}

\title{Bernhard Riemann, the Imprecise Probabilist}
\Affiliation{Warwick}[Department of Computer Science]
    {University of Warwick}{UK}
\Author{Michele}{Caprio}{Warwick}
\begin{document}
\maketitle
\begin{abstract}
In the spirit of Broughan's work, we establish a new equivalent formulation of the Riemann Hypothesis within the theory of imprecise probabilities. We construct a statistical experiment in which the aim is to estimate the probability of success under a different input distribution from the one used to collect the observations, given a convex set of plausible population distributions, called a credal set. We know neither which of these distributions describes the population, nor the response function governing the probability of success; nevertheless, a single procedure can estimate this probability with arbitrarily small expected absolute error, for each distribution in the credal set. For any prescribed accuracy, a common sample size suffices for all admissible response functions, although it may vary across the credal set. This guarantee can be extended uniformly across the entire credal set {\em if and only if the Riemann Hypothesis holds}. For more general families of population distributions, we characterise when such uniform guarantees are possible and determine exactly how much estimation error, if any, remains unavoidable even with arbitrarily many observations. The equivalence and its principal supporting results are formally verified in Lean, without additional mathematical axioms.
\end{abstract}

\paragraph{A Thank You Note}
There is something of Hilbert's ambition for mechanical reasoning in the pleasure of watching Lean check a proof. Astra, which helped me greatly in developing the mathematics of this paper, can be thought of as a distant descendant of Hilbert's vision of an {\em Entscheidungsmaschine}. With Riemann's work in Göttingen and Thomas Augustin's contributions to Imprecise Probability theory in mind, this paper is a thank you note to German mathematics. The full disclosure of AI assistance appears below.

\section{A Question From Blackwell's}
During a somewhat recent visit to Oxford, I found the time to indulge in one of my favourite intellectual activities, namely taking a walk---the city's architecture and history, I must say, positively encourage the habit. A stop at the celebrated Blackwell's bookshop was therefore almost inevitable. There, I was struck by Kevin Broughan's three volumes \citep{Broughan2017Arithmetic,Broughan2017Analytic,Broughan2023Further} on the \emph{Equivalents of the Riemann Hypothesis}, which I could not help but buy. 

Having found some time to browse through them, the idea that another equivalent formulation of the Riemann Hypothesis (RH) might be found within the theory of imprecise probabilities started to take shape. And while three volumes ought to have discouraged further work on this, they had the opposite effect.



Levent Alp\"oge's subsequent announcement of a proof of RH developed with Claude, the ensuing formal verification effort, and several attempts to explain its arguments encouraged me to investigate the question seriously with Astra's assistance. On 21 November 2026, the Lean FRO and Mathlib Initiative certified both the formal statement and proof, and efforts to produce a human readable exposition are ongoing \citep{Alpoge2026Remark,LeanMathlib2026,Rubinstein2026Project}; the result we present here uses none of Alp\"oge's argument, and has a distinctly statistical flavour. As it turns out, a seemingly innocent question about statistical inference under imprecision leads us straight to the Riemann Hypothesis. 


\subsection{The Statistical Question}

Consider the following \emph{Gedankenexperiment} (thought
experiment): a device plays sounds at different levels of
intensity. For each individual, we select an intended sound
level at random, independently of their age. The sound level
actually reaching them may differ from the intended level,
owing, for example, to imperfections in the device or variations
in how the headphones are worn. We record the individual's age,
the intended sound level and whether they report hearing the
sound; we do not observe the actual sound level. We assume,
however, that the difference between the intended and actual
levels has a known probability distribution that may depend
on age, but not on the intended level.

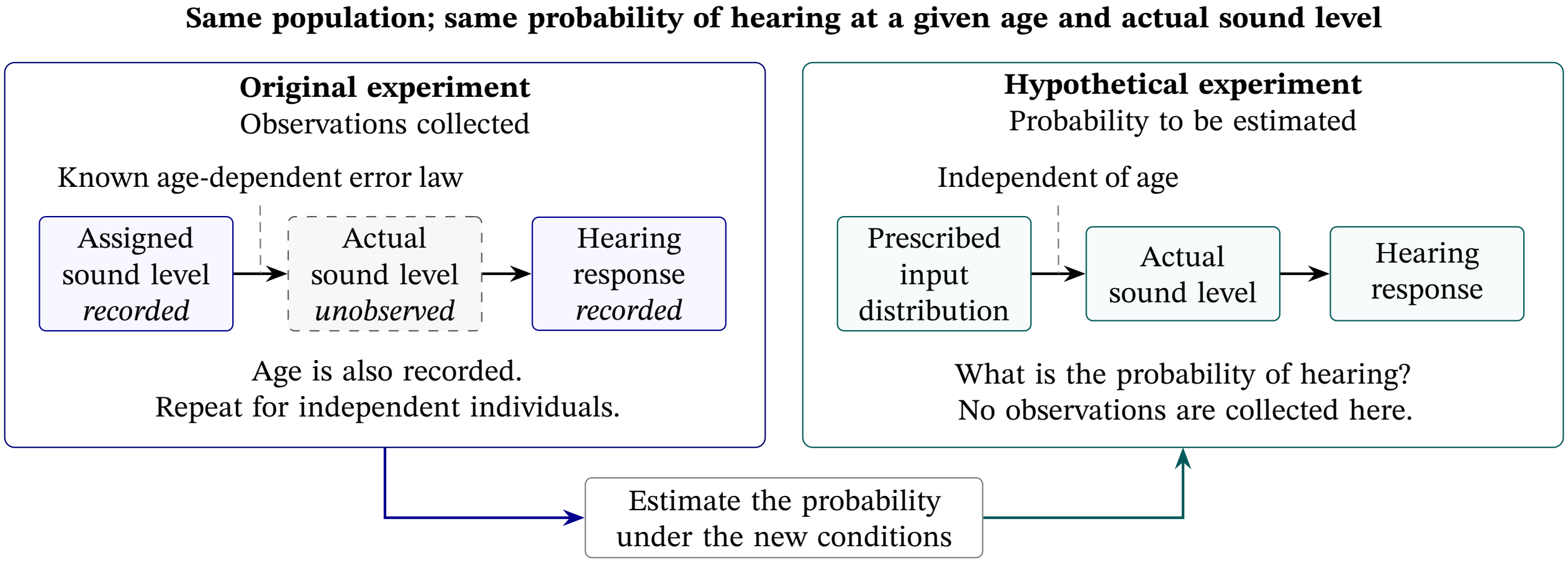
\begin{figure*}[t]
\centering
\begin{tikzpicture}[
  x=1cm,y=1cm,>=Stealth,
  box/.style={draw=blue!55!black,fill=blue!3,rounded corners=2pt,
              align=center,text width=1.85cm,minimum height=1cm,
              inner sep=3pt,font=\small},
  note/.style={align=center,font=\small},
  arrow/.style={->,thick}
]
\node[note,text width=16cm] at (8.3,.45)
  {\textbf{Same population; same probability of hearing at a given age and actual sound level}};

\draw[rounded corners=3pt,blue!45!black] (0,0) rectangle (8.1,-4.1);
\draw[rounded corners=3pt,teal!70!black] (8.5,0) rectangle (16.6,-4.1);
\node[note,text width=7.5cm] at (4.05,-.45)
  {\textbf{Original experiment}\\Observations collected};
\node[note,text width=7.5cm] at (12.55,-.45)
  {\textbf{Hypothetical experiment}\\Probability to be estimated};

\node[box] (assigned) at (1.4,-2.25) {Assigned\\sound level\\\emph{recorded}};
\node[box,dashed,draw=black!65,fill=black!3] (actual) at (4.05,-2.25)
  {Actual\\sound level\\\emph{unobserved}};
\node[box] (hearing) at (6.65,-2.25) {Hearing\\response\\\emph{recorded}};
\draw[arrow] (assigned)--(actual);
\draw[arrow] (actual)--(hearing);
\node[note] (error-note) at (2.72,-1.25)
  {Known age-dependent error law};
\draw[thin,densely dashed,black!55]
  (error-note.south) -- ($(assigned.east)!0.5!(actual.west)$);
\node[note,text width=7.4cm] at (4.05,-3.5)
  {Age is also recorded.\\Repeat for independent individuals.};

\node[box,draw=teal!70!black,fill=teal!3] (law) at (9.9,-2.25)
  {Prescribed\\input\\distribution};
\node[box,draw=teal!70!black,fill=teal!3] (newactual) at (12.55,-2.25)
  {Actual\\sound level};
\node[box,draw=teal!70!black,fill=teal!3] (newhearing) at (15.15,-2.25)
  {Hearing\\response};
\draw[arrow] (law)--(newactual);
\draw[arrow] (newactual)--(newhearing);
\node[note] (independent-note) at (11.22,-1.25)
  {Independent of age};
\draw[thin,densely dashed,black!55]
  (independent-note.south) -- ($(law.east)!0.5!(newactual.west)$);
\node[note,text width=7.4cm] at (12.55,-3.5)
  {What is the probability of hearing?\\No observations are collected here.};

\node[note,text width=4cm,draw=black!50,fill=white,
      rounded corners=2pt,minimum height=.75cm] (estimate) at (8.3,-4.85)
  {Estimate the probability\\under the new conditions};
\draw[arrow,blue!55!black] (4.05,-4.1)--(4.05,-4.85)--(estimate.west);
\draw[arrow,teal!70!black] (estimate.east)--(12.55,-4.85)--(12.55,-4.1);
\end{tikzpicture}
\caption{The thought experiment compares two ways of generating the actual
sound level. Only the original experiment supplies data: age, assigned sound
level and hearing response. These observations are used to estimate the
probability of hearing under the hypothetical input distribution. The population
distribution and the response function are unchanged. Section~\ref{sec:model}
gives the mathematical formulation and chooses a Gaussian distribution
for the new input.}
\label{fig:thought-experiment}
\end{figure*}

Now consider a hypothetical change in how the sound is
delivered. The actual sound level would be drawn from a
prescribed distribution, independently of age. The population
would remain the same, as would the probability of hearing
at any given age and actual sound level. We wish to estimate
the probability that an individual drawn from this population
would hear a sound under the new conditions. We collect no
observations under those conditions: our estimate must use
only the observations from the original experiment; 
Figure~\ref{fig:thought-experiment} illustrates the two scenarios.

Our knowledge of the population is imprecise: a credal set
specifies the age distributions we regard as plausible; one
unknown member of this set generates the entire sample. We
also do not know the response function, which gives the
probability of hearing at a given age and actual sound level,
but assume that it belongs to a prescribed class.

We measure accuracy by the expected absolute difference
between the estimated and true probabilities under the new
conditions. The following distinction is central to the paper.

\begin{center}
\setlength{\fboxsep}{7pt}
\fbox{%
\begin{minipage}{\dimexpr\linewidth-2\fboxsep-2\fboxrule\relax}
\small
\textbf{The equivalence in words}

\medskip
For the experiment and credal set constructed below:

\medskip
\textbf{At each fixed population.}
One estimation procedure achieves any prescribed accuracy
with sufficiently many observations. The required sample
size may depend on the population distribution.

\medskip
\textbf{Across the whole credal set.}
The same procedure achieves every prescribed accuracy with
a sample size that is independent of the population
distribution \emph{if and only if the Riemann Hypothesis holds}.

\medskip
Both guarantees are uniform over the permitted response
functions. 
Theorem~\ref{thm:rh} gives the formal statement.
\end{minipage}%
}
\end{center}

The second demand is stronger. For a given accuracy, the
required sample size may be finite at every population yet
unbounded across the credal set. In comparing these demands,
we change the scope of the guarantee; each sample still comes
from one fixed population.

This distinction is well known, including within imprecise
probability theory \citep{walleyfine1982,cattaneo2017}.
Our contribution is to characterise what determines the
uniform guarantee in this experiment. Two response functions
may generate almost indistinguishable observations under the
original conditions while implying different probabilities
of hearing under the new ones. We show how limiting population
distributions can sustain this ambiguity, and determine
exactly how much estimation error it can leave. The choice
of the input error distribution will connect this statistical
obstruction to the zeros of the Riemann zeta function.

\subsection{Enough Number Theory to Ask the Question}\label{enough}
Primes are deterministic, but their irregular spacing invites a familiar statistical comparison: a general trend and deviations from it. If $\pi(x)$ counts primes not exceeding $x$ and $\operatorname{Li}(x)=\int_2^x 1/\log t \text{d}t$, the prime number theorem \citep[Section~4.2]{Broughan2017Arithmetic} states that
$\lim_{x\to\infty}\frac{\pi(x)}{\operatorname{Li}(x)}=1$.
In other words, the logarithmic integral $\operatorname{Li}(x)$ approximates the number of primes not exceeding $x$ with a relative error that vanishes as $x$ grows. The Riemann Hypothesis (RH) is equivalent to the much finer bound \citep{Broughan2017Arithmetic}
\[
 \pi(x)-\operatorname{Li}(x)=O(\sqrt{x}\log x),
 \qquad x\to\infty.
\]

For a complex number $z$ with real part $\Re z>1$, the Riemann zeta function is defined as $\zeta(z)=\sum_{m=1}^{\infty}m^{-z}$. Its connection with the distribution of prime numbers becomes apparent through Euler's product formula,
$$\zeta(z)=\prod_{p\text{ prime}}\frac{1}{1-p^{-z}},$$
where the product is taken over all prime numbers. Although the series $\sum_{m=1}^{\infty}m^{-z}$ converges only
for $\Re z>1$, the zeta function can be extended beyond this
region, in particular to $0<\Re z<1$, known as the critical strip.

A classical identity known as the functional equation relates
$\zeta(z)$ to $\zeta(1-z)$. The zeros of $\zeta$ at the negative
even integers follow directly from this identity and are therefore
known as the trivial zeros. All other zeros lie in the critical strip.
The Riemann Hypothesis states that all these nontrivial zeros lie on
the vertical line $\Re z=1/2$, known as the critical line.
The functional equation also implies that if $z$ is a nontrivial
zero, so is $1-z$. Consequently, RH is equivalent to the absence
of zeros in the region $1/2<\Re z<1$ \citep{Broughan2017Analytic}.
It is this latter formulation that we shall use in what follows.


\subsection{Where the Imprecision Enters}

Returning to our hearing experiment, a sequence of distributions in our credal set may converge to one that assigns positive probability to a particular age. Suppose that, for individuals of that age, two different response functions give the same probability of hearing a sound at every intended sound level used in the original experiment. No matter how many observations we collect from individuals of that age, we cannot distinguish between the two functions under the original experimental conditions; yet the two functions may give different probabilities of success when the actual sound levels follow the new prescribed distribution.

There is, however, a further subtlety. It seems reasonable to assume that small changes in age or sound intensity should lead to correspondingly small changes in the probability of hearing a sound. We formalise this assumption by imposing a common Lipschitz bound on the response functions. Suppose now that the limiting distribution assigns positive probability to other ages in every interval around the age at which the two response functions cannot be distinguished. Although observations from individuals of that particular age alone do not suffice to resolve the ambiguity, observations from individuals of neighbouring ages may provide the missing information. We show that, in our experiment, this is indeed sufficient. If, on the other hand, there is an interval around the age in question in which the limiting distribution assigns positive probability only to that age, then the ambiguity can persist. We shall characterise precisely when this occurs.

One may reasonably wonder at this point what any of this has to do with prime numbers. The connection lies in the distribution of the difference between the intended and actual inputs. As we shall see, for the family of distributions we introduce below, whether observations from individuals of a given age suffice to distinguish different response functions is determined by the zeros of the Riemann zeta function.

The mathematical connection builds on a rich literature. Salem characterised RH through the uniqueness of solutions to an integral equation \citep{salem1953,patkowski2023}, and our approach draws on the same mathematical ideas and on classical results on the completeness of location families \citep{wiener1932,isenbeck1992}. Related work includes probabilistic equivalents of RH \citep{nakamura2015,darseshillion2021} and formulations arising from inverse spectral problems \citep{lapidusmaier1995}. Our work continues a tradition spanning at least three decades at the intersection of IP theory and number theory, in which finitely additive probabilities have been used to investigate uniformity on the integers and the probabilities of primality and coprimality \citep{kadaneohagan1995,schirokauerkadane2007,specekadane2020,leikadane2020}. What distinguishes our contribution is the equivalence between
RH and uniform learnability of a probability of success from
independent and identically distributed (IID) observations across
a particular population assessment. More generally, we characterise
how the supports of limiting population distributions determine
whether uniform learning is possible.

The argument proceeds in three stages.
Section~\ref{sec:model} specifies the observations, the
probability to be estimated and the population assessment.
Section~\ref{sec:compact} shows how ambiguities at limiting
populations determine the best uniform estimation guarantee.
Section~\ref{sec:arithmetic} then constructs the error
distributions that connect those ambiguities to RH.
Section~\ref{sec:support} explains which other population
assessments permit uniform learning, and
Section~\ref{sec:discussion} returns to the implications for
statistical inference under imprecision.

\section{An Experiment With an Imprecise Population}
\label{sec:model}

Let us now give a mathematical formulation of the experiment described above. We first specify what we observe and what we wish to estimate, and then formalise our partial knowledge of the population.

\subsection{What is Sampled and What is Sought}

Let $I=(1/2,1)$ and $J=[-1,1]$. Let $S\in I$ denote a numerical characteristic of an individual sampled at random from the population, which in our hearing experiment corresponds to their rescaled age. We assume that $S\sim\nu$, where $\nu$ is an unknown Borel probability measure on $I$. Let $A\sim\Unif(J)$ be the intended input (the rescaled sound
intensity in our hearing experiment), independent of $S$,
and denote its law by $H$. The actual input $X=A+U_S$ (the sound intensity reaching
the individual in our hearing experiment) differs from
the intended input by $U_S$. Conditional on $S=s$, this deviation has known density $k_s$ and is independent of $A$.

The unknown response function is
\[
 q(s,x):=\Pr(Y=1\mid S=s,X=x),
\]
the probability that an individual of age $s$ reports hearing
a sound whose actual level is $x$. Conditional on age and
actual level, we assume that the response does not depend
on the intended level,
\[
 Y\mid S,X,A\sim\operatorname{Bernoulli}(q(S,X)).
\]
We observe only $O=(S,A,Y)$; the actual input $X$ is hidden.
Writing $q_s(x)\equiv q(s,x)$, the success probability conditional
on the variables we observe is
\[
\begin{gathered}
 \Pr(Y=1\mid S=s,A=a)=(K_s q_s)(a),\\
 (K_s q_s)(a):=\int_\R q(s,a+y)k_s(y)\,\text{d}y.
\end{gathered}
\]
Here, $K_s$ is the averaging operator induced by the known
error density $k_s$. The observations therefore reveal an
average of the unknown response over possible actual sound
levels. This is a {\em Berkson error model}
\citep{delaiglehallqiu2006,meister2010bounded}.

As discussed above, we assume that small changes in an individual's characteristic or in the actual input lead to correspondingly small changes in the probability of success. More precisely, throughout the paper, $\Q$ denotes the fixed class of functions $q:I\times\R\to[0,1]$ satisfying
\begin{equation}\label{eq:lip}
 |q(s,x)-q(t,y)|\le |s-t|+|x-y|.
\end{equation}
The common Lipschitz bound is particularly important because it allows information about the response at one value of $S$ to inform us about the response at neighbouring values.

To define the probability we wish to estimate, consider a
hypothetical protocol in which the actual input is drawn from
$N(0,\tau^2)$, independently of $S$. The parameter $\tau>0$
is fixed independently of the sample size. The population
distribution $\nu$ and the response function $q$ are the same
as in the original experiment. If $h_\tau$ denotes the
Gaussian density, the probability of hearing under this
protocol is
\begin{equation}\label{eq:target}
 T_{\nu,q}
 =\int_I\int_\R q(s,x)h_\tau(x)\,\text{d}x\,\nu(\text{d}s).
\end{equation}
No observations from this hypothetical protocol are available: we must estimate $T_{\nu,q}$ from independent observations
$O_1,\ldots,O_n$ with common law $P_{\nu,q}$, where
$P_{\nu,q}$ is the distribution of the original observed
triple $(S,A,Y)$.

Given a nonempty class $\M$ of plausible population distributions, we wish to determine how accurately $T_{\nu,q}$ can be estimated without knowing either $\nu$ or $q$. To this end, we define
\begin{equation*}
 R_n(\M)=\inf_{\widehat T_n}\sup_{\nu\in\M \text{, } q\in\Q}
 \E_{P_{\nu,q}^{\otimes n}}\left|\widehat T_n-T_{\nu,q}\right|,
\end{equation*}
where the infimum is taken over all Borel measurable estimators based on the $n$ observations and taking values in $[0,1]$.\footnote{Restricting the estimates to this interval entails no loss of generality, since $T_{\nu,q}$ is itself a probability.}

For any given estimator, the supremum represents its largest possible expected absolute error across all plausible population distributions and response functions. By taking the infimum, we seek the best guarantee that any estimation procedure can provide. Note that a single pair $(\nu,q)$ governs all $n$ observations; neither unknown quantity changes as we collect data.

We say that the probability of success is {\em uniformly learnable over $\M$} if there exists a sequence of estimators whose expected absolute error tends to zero uniformly over $\nu\in\M$ and $q\in\Q$, or, equivalently, if $R_n(\M)\to0$.

\paragraph{An Easy Case to Keep in View}
Imprecise knowledge of the population need not prevent us from estimating the probability of success. To see this, suppose that we know that $q(s,x)=r(s)$, meaning that the probability of hearing a sound depends on the individual's age, but not on the sound level. Changing the distribution of the actual inputs then leaves the probability of success unchanged, and we have $T=\int_I r(s)\,\nu(\text{d}s)$ under both experimental conditions. The observed responses are thus IID Bernoulli random variables with parameter $T$. The proportion of successes $\overline Y_n$ among the $n$ observations satisfies
\[
 \E|\overline Y_n-T|
 \le\sqrt{\operatorname{Var}(\overline Y_n)}
 =\sqrt{\frac{T(1-T)}{n}}
 \le\frac{1}{2\sqrt n},
\]
regardless of the population distribution $\nu$ and the response function $r$. We can therefore guarantee arbitrarily accurate estimation without knowing either of them.

When the response also depends on the actual input, though, changing its distribution may change the probability of success. The question is whether we can estimate this new probability using only the observations from the original experiment.

\subsection{Knowing an Interval, Not a Distribution}\label{knowing-interval}

Returning to our hearing experiment, suppose that we cannot specify the distribution of (rescaled) ages in the population, but can express our partial knowledge of it through a random interval. Put $c=3/4$ and $d=1/4$, and let $R\sim\Unif(0,d)$.\footnote{The random radius $R$ serves only to describe our partial knowledge of the population distribution and is not an additional observed variable.} We require that
\begin{equation}\label{eq:selection}
 S\in[c-R,c+R]
\end{equation}
almost surely, but impose no further restrictions on how $S$ is selected from this interval; in particular, the selection may itself be random. The farther a value is from $c$, the less likely it is to belong to the random interval, thus limiting the probability that can be assigned to that value.

We denote by $\K_0$ the family of all marginal distributions
of $S$ obtained from joint distributions of $(R,S)$ satisfying
$R\sim\Unif(0,d)$ and~\eqref{eq:selection} almost surely. For the equivalence between RH and uniform learnability
established in Theorem~\ref{thm:rh}, we restrict our attention
to the members of $\K_0$ that have densities with respect
to Lebesgue measure, and denote this family by $\M_{\rm ac}$.

Representing partial probabilistic knowledge through the distributions of selections from random sets is well established in the IP literature \citep{artstein1983,miranda2005}. Both $\K_0$ and $\M_{\rm ac}$ are convex, and taking lower and upper envelopes of expectations over either family yields coherent assessments \citep{walley2000}.

To illustrate the difference between the two families, consider $b=7/8$. The random interval contains $b$ precisely when $R\ge1/8$, which occurs with probability $1/2$. We may therefore set $S=b$ whenever $b$ belongs to the random interval, and $S=c$ otherwise. Under this selection rule, the distribution $\nu$ of $S$ assigns probability $1/2$ to both of $b$ and $c$. It belongs to $\K_0$ but, being atomic, does not belong to $\M_{\rm ac}$.
The following lemma establishes the relationship between these two families.

\begin{lemma}[The Population Completion]\label{lem:closure}
Let $\Prob(I)$ denote the set of all Borel probability measures on $I$. In the weak topology on $\Prob(I)$,
\[
 \overline{\M_{\rm ac}}=\K_0,\qquad \K_0\text{ is compact}.
\]
For $b\in I$, the largest possible mass at $b$ in $\K_0$ is $p_b=1-|b-c|/d>0$. In $\M_{\rm ac}$ that mass is always zero.
\end{lemma}

An important observation is that none of the distributions in $\M_{\rm ac}$ assigns positive
probability to an individual age. Yet, for any given age in $I=(1/2,1)$,
there exists a sequence of distributions in $\M_{\rm ac}$
whose weak limit belongs to $\K_0$ and assigns positive
probability to that age. 
As we shall see, these limiting distributions play a crucial role when we seek an estimation guarantee that holds uniformly over $\M_{\rm ac}$.

\begin{proof}[Proof Sketch of Lemma \ref{lem:closure}]
The radius bound gives uniform tightness on the open
interval $I$. Weak limits of joint laws preserve the radius
marginal and the relatively closed selection constraint,
so Prokhorov's theorem \citep{billingsley1999} makes $\K_0$
compact.
Replace a selection $S$ by $(1-\epsilon)S+\epsilon V$, where
$V\mid(R,S)\sim\Unif[c-R,c+R]$ and $0<\epsilon<1$.
The resulting laws remain admissible, are absolutely
continuous and converge weakly to the original, proving
the closure equality.
Finally, mass at $b$ cannot exceed
$\Pr(R\ge|b-c|)=p_b$; selecting $b$ whenever feasible
and $c$ otherwise attains this bound.
Appendix~\ref{app-e} gives the full proof.
\end{proof}

The two classes have the same upper and lower expectations for every bounded continuous gamble, but different upper probabilities for singleton events. We use $\K_0$ to analyse uniform guarantees over $\M_{\rm ac}$, without relaxing the assumption that the population distribution is absolutely continuous.

\section{The Error Left by Indistinguishable Models}
\label{sec:compact}

In Section~\ref{knowing-interval}, we saw that distributions excluded
from our population assessment may nevertheless arise as limits of
admissible ones. We now establish why these limits matter for uniform
estimation of the probability of success.

Before returning to $\M_{\rm ac}$ and $\K_0$, we establish a more
general result. We retain the statistical experiment introduced in
Section~\ref{sec:model}, but consider any nonempty family
$\M\subset\Prob(I)$ of population distributions with compact weak
closure $\K$. We also assume that $s\mapsto k_s$ is continuous in
$L^1(\R)$. The response class $\Q$, the interval of intended inputs
$J$ and the target probability defined in~\eqref{eq:target}
remain unchanged.

We say that two response functions $q_0,q_1\in\Q$ are {\em observationally indistinguishable at $\nu$} if $P_{\nu,q_0}=P_{\nu,q_1}$. Although the two functions give rise to the same distribution of observations, they may yield different probabilities of success under the new experimental conditions. If this is the case, no amount of data collected under the original conditions can tell us which of the two probabilities is correct. Note that, since we observe $S$, two models giving rise to the same distribution of observations must have the same population distribution.

We define the largest possible difference between the probabilities of success associated with observationally indistinguishable response functions, allowing the population distribution to range over $\K$, as
\begin{equation}\label{eq:diameter}
 \Delta(\K)=\max_{\substack{\nu\in\K \text{, } q_0,q_1\in\Q\\
                    P_{\nu,q_0}=P_{\nu,q_1}}}
 |T_{\nu,q_1}-T_{\nu,q_0}|.
\end{equation}

To appreciate the significance of this quantity, imagine that we know the exact distribution of the observations $P_{\nu,q}$. Suppose that two response functions compatible with this distribution yield probabilities of success of $0.4$ and $0.7$ under the new experimental conditions. Whatever our estimate, its absolute error must be at least $0.15$ for one of the two functions. Choosing their midpoint, $0.55$, attains this bound for both.

The following theorem establishes that this simple argument also tells us exactly how much estimation error remains in the worst case as the sample size grows.

\begin{theorem}[The Limiting Robust Error]\label{thm:radius}
The maximum in~\eqref{eq:diameter} exists and
\begin{equation}\label{eq:radius}
 \lim_{n\to\infty}R_n(\M)=\frac{\Delta(\K)}2.
\end{equation}
Moreover, there exists a single sequence of estimators
$(\widehat T_n)_{n\geq1}$, depending on $\K$ and the known
experimental design but not on the unknown pair $(\nu,q)$,
with the following properties.

For every fixed $\nu\in\K$ for which observationally
indistinguishable response functions yield the same probability
of success,
\[
 \lim_{n\to\infty}\sup_{q\in\Q}
 \E_{P_{\nu,q}^{\otimes n}}
 \left|\widehat T_n-T_{\nu,q}\right|=0.
\]
If $\Delta(\K)=0$, the same sequence of estimators satisfies
\[
 \lim_{n\to\infty}\sup_{\nu\in\M\text{, } q\in\Q}
 \E_{P_{\nu,q}^{\otimes n}}
 \left|\widehat T_n-T_{\nu,q}\right|=0.
\]
\end{theorem}

Theorem \ref{thm:radius}, whose full proof is in Appendix \ref{appendix-a}, tells us that we can guarantee arbitrarily accurate estimates uniformly over $\M$ if and only if, for every population distribution in its weak closure $\K$, any two response functions that give rise to the same distribution of observations also yield the same probability of success under the new experimental conditions.

But why should a population distribution outside $\M$ matter?
We show that, for any sample size, an admissible approximation
to such a distribution can make two response functions almost
indistinguishable while their target probabilities remain separated.
Weak convergence alone does not guarantee this; our proof relies
on a total variation identity for the observed binary response.

\begin{proof}[Proof Sketch of Theorem \ref{thm:radius}]
Compactness of $\K\times\Q$ and continuity of the observation
laws and targets ensure that $\Delta(\K)$ is attained.
Retain models whose observation laws are close to the empirical
distribution in a metric for weak convergence. With probability
tending uniformly to one, the interval spanned by their targets
contains the true target and has length at most
$\Delta(\K)+o(1)$, by empirical concentration and compactness.
Its midpoint gives the upper bound.

For the lower bound, fix a maximising pair $q_0,q_1$ at
$\nu_*\in\K$ and choose $\nu_j\in\M$ converging weakly to
$\nu_*$. The function
$\ell(s)=\int_J|K_s(q_{1,s}-q_{0,s})(a)|H(\text{d}a)$
is bounded and continuous. The shared $(S,A)$ marginal
and Bernoulli responses give
\begin{equation}\label{eq:tv}
 \TV(P_{\nu_j,q_0},P_{\nu_j,q_1})
 =\int_I\ell(s) \nu_j(\text{d}s)\longrightarrow0,
\end{equation}
with $\TV$ denoting the total variation metric. The limit is zero by indistinguishability at $\nu_*$.
Choose $j(n)\to\infty$ with this distance at most $n^{-2}$.
The sample laws then have distance at most $n^{-1}$,
while their target gap tends to $\Delta(\K)$. The triangle
inequality on their common part gives the lower bound.

At each fixed $\nu\in\K$ where the observation law determines
the target, compactness makes the same intervals shrink
uniformly over $\Q$: since $S$ is observed, equal limiting
observation laws have population distribution $\nu$.
\end{proof}

The compactness and midpoint arguments draw on classical ideas from
consistent estimation and optimal recovery
\citep{lecamschwartz1960,donoho1994}, while the lower bound is related
to the literature on minimax estimation and inference with almost
unidentified parameters \citep{donohoLiu1991ii,dufour1997}.
It is through~\eqref{eq:tv} that a failure of identifiability
in the weak closure of $\M$ becomes an obstruction to uniform
learning over $\M$ itself.

\section{Where Riemann Enters the Experiment}
\label{sec:arithmetic}

In Section~\ref{sec:compact}, we established that the limiting estimation error depends on whether observationally indistinguishable response functions yield different probabilities of success under the new experimental conditions. So far, we have assumed that, conditional on $S=s$, the deviation $U_S$ from the intended input has known density $k_s$, without specifying its form. We now introduce a particular family of such densities and show how the zeros of the Riemann zeta function enter the picture.

\subsection{A Probability Density with an Arithmetic Transform}

Let $Z$ be the absolute value of a standard logistic random variable, with density
\[
 f(x)=\frac{2e^{-x}}{(1+e^{-x})^2},\qquad x>0.
\]
For $z\in\mathbb C$ with $\Re z>-1$, define
 $M(z)=\int_0^\infty x^z f(x) \text{ d}x$, 
where $x^z=\exp(z\log x)$.
For each $s\in I$, we construct a random variable $Z_s$ by weighting the density of $Z$ by $x^s$ and normalising it by $M(s)$, i.e. $f_s(x)=x^sf(x)/M(s)$, $x>0$. Setting $U_s=\log Z_s$, we obtain the following density for the deviation from the intended input,
\begin{equation}\label{eq:kernel}
 k_s(y)=\frac{e^{(1+s)y}f(e^y)}{M(s)}.
\end{equation}

To understand the relevance of this family of densities, let us investigate whether two different response functions can yield identical probabilities of success under the original experimental conditions. Suppose that, for a given $s\in I$, the characteristic function of $U_s$ vanishes at some $t\neq0$, that is, $\E e^{itU_s}=0$. Then, regardless of the intended input $a$, we have
\[
 \E[\cos(t(a+U_s))]
 =\Re\left(e^{ita}\E e^{itU_s}\right)=0.
\]
Consider now two response functions, 
 $q_\pm(s',x)=\frac12\pm\varepsilon\cos(tx)$, 
where $\varepsilon>0$ is sufficiently small for both functions to belong to $\Q$. Under the original experimental conditions, both functions give a probability of success of $1/2$ for individuals with characteristic $s$, regardless of the intended input. Observations from these individuals therefore cannot distinguish between the two response functions.

Under the new experimental conditions, however, $X\sim N(0,\tau^2)$, and we have $\E\cos(tX)=e^{-\tau^2t^2/2}>0$: the two response functions thus yield different probabilities of success.
We are therefore interested in determining when the characteristic
function of $U_s$ vanishes, since its zeros reveal which components
of the response function cannot be recovered from the observations.
It is here that the Riemann zeta function makes its appearance.

\begin{lemma}[The Arithmetic Mechanism]\label{lem:arithmetic}
Let
\[
 B=\{b\in I:\zeta(b+it)=0\text{, for some }t\in\R\}.
\]
Then,
$$B=\emptyset \iff \text{RH}.$$
For the family of
densities $(k_s)_{s\in I}$ defined in~\eqref{eq:kernel},
the following properties hold.
\begin{enumerate}[label=(\roman*)]
\item $s\mapsto k_s$ is $L^1$ continuous, and
\begin{equation}\label{eq:mellin}
 M(z)=2\Gamma(1+z)(1-2^{1-z})\zeta(z).
\end{equation}
The Fourier transform $m_s(t)=\int e^{-ity}k_s(y) \text{ d}y$ satisfies
\begin{equation}\label{eq:multiplier}
 m_s(t)=\frac{M(s-it)}{M(s)}.
\end{equation}
Here~\eqref{eq:mellin} holds for $\Re z>0$, with the value at $1$ filled by continuity. The real zeros of $m_s$ correspond exactly to zeta zeros on $\Re z=s$.
\item For bounded measurable $u$, if $K_su=0$ almost everywhere on $J$, then $K_su=0$ on $\R$. If $s\notin B$, this implies $u=0$ almost everywhere.
\item $B$ is countable. For every $L>0$, there are only finitely many values of
$s\in I$ for which $m_s(t)=0$ for some $t\in[-L,L]$. If $m_b(\gamma)=0$, then $K_bu(a)=0$ for every $a\in\R$,
where $u(x)=\cos(\gamma x)$.
\end{enumerate}
\end{lemma}

Lemma \ref{lem:arithmetic}, whose full proof is in Appendix \ref{app-b}, tells us that, for any $s\notin B$, knowing the
probability of success for every intended input in $J$
suffices to determine the response function $q_s$ uniquely.
For $s\in B$, however, there are different response functions
that cannot be distinguished under the original experimental
conditions, yet yield different probabilities of success under
the new ones.
Since $B$ is countable, any atomless population
distribution assigns probability zero to it. However, as a
consequence of Lemma~\ref{lem:closure}, weak limits of distributions
in $\M_{\rm ac}$ may assign positive probability to individual
points in $B$.

\begin{proof}[Proof Sketch of Lemma \ref{lem:arithmetic}]
Dominated convergence gives $L^1$ continuity of the tilted densities.
The substitution $x=e^y$ gives~\eqref{eq:multiplier}; in the Mellin
formula~\eqref{eq:mellin}, only the zeta factor can vanish for $s\in I$.
For bounded measurable $u$, analytic continuation extends $K_su=0$
almost everywhere on $J$ to all of $\R$. Dividing by $m_s$ on the
compact Fourier support of a Schwartz test $\psi$ gives $\int u\psi=0$
whenever that support avoids the zeros of $m_s$. With no real zeros
these tests are dense in $L^1$. Isolation of zeta zeros and the pole
at $1$ give finiteness in each bounded frequency band; a zero makes
the corresponding cosine invisible.
\end{proof}


\subsection{The Central Equivalence}\label{central-sec}
We are now in a position to establish the main result of the paper.
\begin{theorem}[RH and Population Uncertainty]\label{thm:rh}
Consider the experiment introduced in Section~\ref{sec:model},
with the densities $k_s$ defined in~\eqref{eq:kernel},
the response class $\Q$ defined by~\eqref{eq:lip},
and the population assessment $\M_{\rm ac}$ with weak
closure $\K_0$.

For any fixed $\tau>0$, there exists a single sequence
of Borel measurable estimators $(\widehat T_n)_{n\geq1}$
of $T_{\nu,q}$, whose construction requires knowledge
of neither $\nu$ nor $q$, such that, for every fixed
atomless $\nu\in\K_0$,
\begin{equation}\label{eq:individual}
 \lim_{n\to\infty}\sup_{q\in\Q}
 \E_{P_{\nu,q}^{\otimes n}}|\widehat T_n-T_{\nu,q}|=0.
\end{equation}
Moreover,
\begin{equation*}
 \lim_{n\to\infty}R_n(\M_{\rm ac})=0 \iff \RH.
\end{equation*}
The same sequence of estimators satisfies
\[
 \lim_{n\to\infty}\sup_{\nu\in\M_{\rm ac},\,q\in\Q}
 \E_{P_{\nu,q}^{\otimes n}}|\widehat T_n-T_{\nu,q}|=0 \iff \RH.
\]
\end{theorem}

The equivalence reflects two distinct features of the
experiment. At every fixed atomless population, the
exceptional ages form a null set, so the target remains
identifiable regardless of RH.

Uniform learning, however, is governed by the weak
closure of the credal assessment. If RH were false,
an isolated exceptional age could produce an
identifiability obstruction at a limiting population,
preventing a uniform guarantee over the assessed
densities.

\begin{proof}[Proof Sketch of Theorem \ref{thm:rh}]
Lemma~\ref{lem:arithmetic} implies that observationally
indistinguishable response functions agree at $\nu$-almost
every age outside $B$. Since $B$ is countable, the target
probability is identifiable at every atomless $\nu\in\K_0$.
Theorem~\ref{thm:radius} therefore supplies one estimator
sequence satisfying~\eqref{eq:individual}.
Under RH, $B=\emptyset$, so identifiability holds throughout
$\K_0$. Lemma~\ref{lem:closure} and
Theorem~\ref{thm:radius} then give uniform consistency
for the same sequence.

Conversely, a zero $b+i\gamma$ with $b\in I$ supplies an
invisible cosine at age $b$. Selecting $b$ whenever the
random interval contains it, and $c$ otherwise, gives
$\nu_*\in\K_0$ supported on $\{b,c\}$ with positive mass at $b$.
For $b\ne c$, small perturbations of $1/2$ proportional to
$|s-c|\cos(\gamma x)$ belong to $\Q$ and leave the
observations unchanged: they vanish at $c$ and are
invisible at $b$. Their target probabilities differ because
the Gaussian mean of the cosine is
$e^{-\tau^2\gamma^2/2}>0$.
For $b=c$, use $\nu_*=\delta_c$ and perturbations proportional
to $\cos(\gamma x)$ instead.
Thus $\Delta(\K_0)>0$. Lemma~\ref{lem:closure} and the
lower bound in Theorem~\ref{thm:radius} transfer this
obstruction to a positive limiting minimax error over
$\M_{\rm ac}\times\Q$.
Appendix~\ref{app-d} gives the full proof.
\end{proof}

\paragraph{When an Excluded Distribution Matters}

\begin{figure}[h!]
 \centering
 \includegraphics[width=\columnwidth]{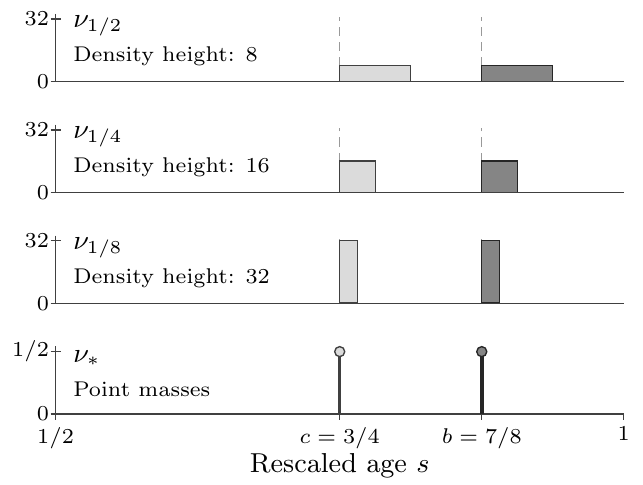}
 \caption{Absolutely continuous distributions in $\M_{\rm ac}$
 approaching a distribution in $\K_0$ that assigns probability
 $1/2$ to each of $c$ and $b$. Each shaded interval in the first
 three panels carries probability $1/2$. The last panel
 represents probability masses rather than densities.}
 \label{fig:population_concentration}
\end{figure}

Let us return to our example with $c=3/4$ and $b=7/8$. For $0<\varepsilon<1$, consider the selection
\[
 S_\varepsilon=
 \begin{cases}
 c+\varepsilon R, & R<1/8,\\
 b+\varepsilon(R-1/8), & R\geq1/8.
 \end{cases}
\]
Both choices belong to the random interval $[c-R,c+R]$. Since $R\sim\Unif(0,1/4)$, the distribution of $S_\varepsilon$ is
\[
 \nu_\varepsilon=
 \frac12\Unif(c,c+\varepsilon/8)
 +\frac12\Unif(b,b+\varepsilon/8).
\]
Thus, $\nu_\varepsilon\in\M_{\rm ac}$ for every $\varepsilon>0$ in the specified range, and
\[
 \nu_\varepsilon\xrightarrow{w}
 \nu_*=\frac12\delta_c+\frac12\delta_b
 \qquad\text{as }\varepsilon\downarrow0.
\]
Figure~\ref{fig:population_concentration} illustrates this convergence.

Suppose, solely to illustrate the reverse implication of Theorem~\ref{thm:rh}, that $b\in B$. At $\nu_*$, the two response functions constructed in the proof give rise to identical distributions of the observations, yet yield different probabilities of success under the new experimental conditions. For any sample size $n$, we can choose $\varepsilon$ sufficiently small that the two distributions of the entire sample are arbitrarily close in total variation, while the corresponding probabilities of success remain separated by a fixed positive amount.

Yet, for each fixed $\varepsilon>0$, our common estimation procedure eventually achieves arbitrarily high accuracy. The population distribution remains fixed as we collect data;
it is our choice of $\nu_\varepsilon$ in establishing the lower
bound that depends on the sample size. Note that the two models share the same population distribution
$\nu_\varepsilon$ and differ only in their response functions.
The lower bound would therefore apply even if the statistician
were told the population distribution. Imprecision enters here
through the requirement that our estimation guarantee hold across
the entire family, rather than merely through ignorance of which
distribution generated the observations.

What is particularly interesting from an IP perspective is that the potential obstruction to learning is invisible when we consider each admissible population distribution separately. {\em It emerges only when we consider the family of distributions as a whole.} Thus, the statistical consequences of imprecision depend not only on the properties of the distributions we regard as plausible, but also on the properties of their weak limits. In our experiment, whether these limits can obstruct uniform learning over $\M_{\rm ac}$ is determined exactly by the Riemann Hypothesis.

Combined with Alp\"oge's formally verified proof of RH \citep{Alpoge2026Remark,LeanMathlib2026}, our theorem establishes that the success probability in our experiment is uniformly learnable over $\M_{\rm ac}$.


\section{Which Forms of Imprecision Matter?}
\label{sec:support}

In Section \ref{central-sec}, we saw how a limiting population
distribution assigning positive probability to a point in $B$
could prevent uniform learning. But is the presence of an atom
at a point in $B$ sufficient for this to happen? As we shall see, the answer is no.

Recall that a point $s$ belongs to the support of $\nu$ if
every neighbourhood of $s$ in $I$ has positive probability
under $\nu$. Such a point is {\em isolated} if some neighbourhood
of it contains no other point of the support. A distribution may assign positive probability to a point $s$
while having other points of its support arbitrarily close to
$s$. The common Lipschitz bound on our response functions
relates the probabilities of success at neighbouring values
of $S$. As we shall see, information obtained at these
neighbouring values can resolve an ambiguity that observations
at $s$ alone cannot resolve.

\begin{theorem}[The Support Criterion]\label{thm:support}
Consider the experiment of Theorem~\ref{thm:rh}, but replace
$\M_{\rm ac}$ with any nonempty family $\M\subset\Prob(I)$
of population distributions with compact weak closure $\K$.
Then, $\lim_{n\to\infty}R_n(\M)>0$ if and only if there exists
a distribution $\nu\in\K$ whose support contains an isolated
point belonging to $B$.
\end{theorem}

Thus, even if $B$ were nonempty, suitably chosen families of
population distributions would permit uniform learning.
For instance, this would be the case if every distribution
in $\K$ had full support on $I$. The proof shows how the
common Lipschitz bound and the finiteness property established
in Lemma~\ref{lem:arithmetic}(iii) allow us to resolve the
ambiguity at nonisolated points of the support.

\begin{proof}[Proof Sketch of Theorem \ref{thm:support}]
For indistinguishable responses with difference $g_s$,
\eqref{eq:tv} and continuity give $K_sg_s=0$ on $J$ at every
supported age $s$. Lemma~\ref{lem:arithmetic}(ii) extends this
equality to $\R$ and gives $g_s=0$ when $s\notin B$.
At an accumulation point take distinct supported ages $s_j\to s_*$.
Each bounded frequency band has only finitely many exceptional ages.
Thus $\int g_{s_j}\psi=0$ eventually for each Schwartz test with
compact Fourier support; continuity and density give $g_{s_*}=0$.
At an isolated support point $b\in B$, a Lipschitz tent localises a small
invisible cosine perturbation of $1/2$. Its positive Gaussian mean at
$b$ and $\nu(\{b\})>0$ separate the targets. Theorem~\ref{thm:radius} gives the result; Appendix~\ref{app-c}
gives the full proof.
\end{proof}

A subtle feature of this result is that, when $b\in B$ is an
accumulation point of the support of $\nu$, the ambiguity at $b$
can be resolved even if the neighbouring points themselves
belong to $B$. This follows from the finiteness property
established in Lemma~\ref{lem:arithmetic}(iii) and the
continuity of the response functions.

To illustrate the role of the support, consider the population
assessment consisting of the single distribution
$\nu=\tfrac12\delta_b+\tfrac12\Unif(I)$.
Since its support is the whole of $I$,
Theorem~\ref{thm:support} guarantees uniform learning
even if $b\in B$.

More generally, suppose that $\M$ has compact weak closure $\K$,
and that there exist a probability measure $\mu$ with full
support on $I$ and a constant $\alpha>0$ such that
$\nu(D)\geq\alpha\mu(D)$, for every $\nu\in\M$ and every
Borel set $D\subseteq I$.
This inequality is preserved under weak convergence, so every
distribution in $\K$ has full support on $I$.
For such families, uniform learnability follows from
Theorem~\ref{thm:support} without invoking RH.

We thus arrive at an interesting observation from an IP perspective. If $B$ were nonempty, excluding atomic distributions would not
by itself guarantee uniform learning, nor would allowing them
necessarily prevent it. What matters is whether the weak closure of our family of plausible population distributions contains a distribution with an isolated point of its support belonging to $B$.



\section{What We Bring Back from Blackwell's}
\label{sec:discussion}

Using observations collected under one input distribution, we
asked whether the probability of success under another distribution could
be estimated when both the response function and the population
distribution were unknown. For our specified experiment and
assessment, one procedure achieves arbitrarily small expected
absolute error at every admissible population, uniformly over
the response class. A sample size that works for every
admissible population can be chosen for every prescribed
accuracy if and only if RH holds. A change in the order of two
quantifiers therefore changes the mathematical content of the
guarantee substantially.

The general result explains why this is a question about the
structure of imprecision. To obtain a uniform guarantee over
an assessment $\M$, the probability of success under the new
experimental conditions must be determined by the distribution
of the original observations at every population in the weak
closure $\K$ of $\M$. Distributions explicitly excluded from the
assessment can therefore still govern whether such a guarantee
exists. They matter through admissible distributions that
approximate them, each describing one fixed population
throughout the entire sample. The  consequences
of an assessment depend on how its members can concentrate,
as well as on which distributions it contains.

In our construction, arithmetic and population uncertainty
have distinct roles. The zeros of the Riemann zeta function
identify ages at which the original experiment can conceal
differences between response functions. The support criterion
determines whether those differences can persist under the
common regularity assumption. An isolated exceptional age can
sustain an ambiguity, while supported ages accumulating nearby
resolve it. This explains why the geometry of the support,
rather than the presence of an atom alone, determines the
obstruction.

The response class also matters. With the error distributions
used here, requiring the probability of hearing to be
nondecreasing in the actual sound level gives uniform learning
for every population assessment with compact weak closure,
without invoking RH. Appendix~\ref{app:monotonicity} proves this
claim. Thus, restrictions on either population uncertainty or
the response functions can change what the observations allow
us to learn.

These results establish existence for a deliberately
constructed statistical experiment; they do not yet provide an
effective sample size for a prescribed accuracy. Obtaining
such bounds calls for quantitative control of how population
distributions may concentrate and how strongly the original
experiment can attenuate differences between response
functions. Which restrictions would yield useful learning
rates and computationally practical estimation procedures?
For more general error distributions, a further question is
how to recognise the relevant obstructions directly from a
random set assessment.

The main equivalence and its principal supporting results
have been formally verified in Lean.
Appendix~\ref{app:verification} specifies the scope of that
verification and the materials needed to reproduce it.

What began with a purchase at Blackwell's has led to {\em a
connection between the distribution of prime numbers and the
statistical consequences of imprecision}. The 
question remains a familiar one: when can observations
collected under one set of conditions support reliable
predictions under another, and how much does the answer
depend on what we know about the population?

Perhaps the title of this paper is not entirely unjustified:
Riemann himself described his assertion as
{\em sehr wahrscheinlich} (very probable,
\citep[p.~674]{Riemann1859}).
He was kind enough to leave the interval unspecified.

\additionalinfo

\begin{acknowledgements}
I would like to acknowledge funding from the Prob\_AI Hub and the London Mathematical Society. 
\end{acknowledgements}

\begin{aidisclosure}
OpenAI's ChatGPT Astra and its specialist subagents 
assisted with mathematical exploration,
the development of theorems and proofs, literature review,
Lean formalisation, and manuscript preparation.
Of course, I take full responsibility for the contents of this manuscript. 
\end{aidisclosure}

\printbibliography

\newpage
\appendix
\onecolumn

\title{Bernhard Riemann, the Imprecise Probabilist\\(Supplementary material)}
\maketitle

\section{Full Proof of Lemma \ref{lem:closure}}\label{app-e}

Every selection satisfies
$\Pr(|S-c|>t)\le1-t/d$ for $0<t<d$. This gives uniform tightness on the \emph{open} interval $I$. Joint laws of $(R,S)$ are tight; a weak limit preserves the radius marginal and the relatively closed constraint $|S-c|\le R$. Prokhorov's theorem \citep{billingsley1999} makes their marginal image $\K_0$ compact. Boundedness of $I$ alone would not suffice.

Given an admissible $(R,S)$, use fresh randomness to draw $V$ uniformly on $[c-R,c+R]$. Then $S_\epsilon=(1-\epsilon)S+\epsilon V$ is admissible and absolutely continuous for $0<\epsilon<1$. It converges almost surely to $S$, proving the closure equality. Finally a selection can equal $b$ only when $R\ge|b-c|$. Choosing $b$ then and $c$ otherwise attains $p_b$. \hfill $\square$

\section{Full Proof of Theorem \ref{thm:radius}}\label{appendix-a}

\emph{Compactness.} With locally uniform convergence, $\Q$ is compact and metrisable by Arzelà-Ascoli and a diagonal argument. The range and Lipschitz constraints pass to the limit. Consequently $\K\times\Q$ is compact. Its image
\[
 E=\{(P_{\nu,q},T_{\nu,q}):\nu\in\K,\ q\in\Q\}
\]
is compact as well. To verify continuity, restrict $s$ to a compact subinterval. The densities $k_s(\cdot-a)$, for $a\in J$, form a compact subset of $L^1$, hence have uniformly vanishing tails. Local uniform response convergence therefore gives uniform convergence of conditional means there. Since $\K$ is weakly compact, it is uniformly tight. Hence, the contribution from outside the compact subinterval can be made arbitrarily small, uniformly over $\nu\in\K$. Weak convergence then controls the integrals of the limiting bounded continuous functions. The target uses the same argument with the single Gaussian tail. Equal observation laws form a closed relation, so the maximum exists.

\emph{An estimator.} Write $Pf=\int f \text{d}P$. The idea is to retain models whose distributions of the observations
are sufficiently close to the empirical distribution, and to estimate
the probability of success by taking the midpoint between the smallest
and largest target values associated with these models. On the compact completion $[1/2,1]\times J\times\{0,1\}$ of the row space, choose a countable sup norm dense sequence $(f_j)$ in the unit ball of continuous real functions. The metric
\[
 D(P,Q)=\sum_{j\ge1}2^{-j}|Pf_j-Qf_j|
\]
metrises weak convergence there. If $\widehat P_n$ is the empirical law, the variance bound for each average and summation give $\E D(\widehat P_n,P)\le n^{-1/2}$, uniformly in $P$. With $r_n=n^{-1/4}$, the event $D(\widehat P_n,P)\le r_n$ has probability at least $1-r_n$.

By compactness of $E$, we can select finitely many pairs
$(P',t')\in E$ such that every $(P,t)\in E$ is within distance
$n^{-1}$ of a selected pair under the metric $d((P,t),(P',t'))=\max\{D(P,P'),|t-t'|\}$. Retain only the selected pairs $(P',t')$ satisfying
$D(P',\widehat P_n)\le r_n+n^{-1}$. Denote by
$t_{\min}$ and $t_{\max}$ the smallest and largest
target values among the retained pairs, respectively,
and construct the interval
 $[t_{\min}-n^{-1},t_{\max}+n^{-1}]\cap[0,1]$.
The expansion by $n^{-1}$ accounts for the approximation
error introduced by the finite collection of pairs; if no pair is retained, use the interval $[0,1]$. This is a Borel interval. On the preceding event it covers the true target. Compactness gives
\[
 \omega(r)=\max_{\substack{(P,t),(P',t')\in E\\D(P,P')\le r}}|t-t'|
 \ \downarrow\ \Delta(\K),\quad r\downarrow0;
\]
a sequence violating the claim would have a convergent subsequence with equal limiting observation laws. The interval length on that event is at most $\omega(2r_n+2/n)+2/n$. Since the estimation error is bounded by $1$, the midpoint estimator satisfies $R_n(\M)\le \frac{\omega(2r_n+2/n)}{2}+\frac1n+r_n$. Letting $n\to\infty$ establishes the upper bound in~\eqref{eq:radius}.

\emph{The lower bound.} Choose a maximising pair at $\nu_*\in\K$ and one sequence $\nu_j\in\M$ converging weakly to $\nu_*$. Keep both responses fixed. The bounded continuous function
 $$\ell(s)=\int_J|K_s(q_{1,s}-q_{0,s})(a)| \text{ } H(\text{d}a)$$
satisfies the exact binary identity
\begin{equation*}
 \TV(P_{\nu_j,q_0},P_{\nu_j,q_1})
 =\int_I\ell(s) \nu_j(\text{d}s)\longrightarrow0.
\end{equation*}
Here $\TV(P,Q)=\sup_D|P(D)-Q(D)|$. The identity follows because the two observation laws share the same $(S,A)$ marginal, and the total variation distance between two Bernoulli distributions is the absolute difference between their parameters. The limiting integral vanishes since $P_{\nu_*,q_0}=P_{\nu_*,q_1}$. Both target probabilities converge by continuity. At sample size $n$ select $j(n)$ so that row TV is at most $n^{-2}$ and the target gap is at least $\Delta(\K)-n^{-1}$. Product TV is at most $n$ times row TV. The common part of the two product measures thus has mass at least $1-1/n$. Integrate $|z-t_0|+|z-t_1|\ge|t_1-t_0|$ against it. Every estimator has maximum risk at least 
 $\tfrac12(\Delta(\K)-1/n)(1-1/n)$. 
This proves the lower bound using actual assessed populations. 

\emph{Consistency at each identified population.}
Fix $\nu\in\K$ such that $P_{\nu,q_0}=P_{\nu,q_1} \Longrightarrow T_{\nu,q_0}=T_{\nu,q_1}$, for all $q_0,q_1\in\Q$. If true responses $q_j$ at this fixed $\nu$ and candidate pairs $(P_j,t_j)\in E$ had $D(P_j,P_{\nu,q_j})\to0$ but absolute target gaps bounded away from zero, compactness would give two limits with equal observation laws and separated targets. Since $S$ is observed, equality of the limiting observation laws
implies that both limiting population distributions are $\nu$,
contradicting the assumed identifiability of the target at $\nu$. Thus the local target gaps vanish uniformly over true responses. Apply this fact to the same midpoint construction with finite nets.
On the event $D(\widehat P_n,P_{\nu,q})\le r_n$, every retained
centre has its observation law within $2r_n+n^{-1}$ of $P_{\nu,q}$.
Hence the target values of all retained centres approach the true
target uniformly over $q\in\Q$. Since the estimation error is
bounded and the probability of the complementary event tends to zero
uniformly, the expected absolute error tends to zero uniformly over
$q\in\Q$. \hfill $\square$

\subsection{Monotone Response Functions}
\label{app:monotonicity}
Restrict $\Q$ to functions for which $x\mapsto q(s,x)$ is
nondecreasing for every $s\in I$. This subclass remains compact
under locally uniform convergence. Fix $\nu\in\K$ and two
response functions $q_0,q_1$ in this subclass satisfying
$P_{\nu,q_0}=P_{\nu,q_1}$.
For $\nu$-almost every $s$, their difference
$g_s=q_{1,s}-q_{0,s}$ has bounded variation and
satisfies $K_sg_s=0$ on $\R$ by Lemma~\ref{lem:arithmetic}(ii).
Its distributional derivative $\mu_s$ is a finite signed measure.
Differentiating the convolution and taking Fourier transforms gives
$\widehat\mu_s(t)m_s(-t)=0$ for every $t\in\R$,
where $\widehat\mu_s$ denotes the Fourier transform of $\mu_s$.
By~\eqref{eq:multiplier}, $m_s$ extends holomorphically to a
neighbourhood of $\R$. Since $m_s(0)=1$, its real zeros are isolated. Continuity of $\widehat\mu_s$
therefore implies that $\widehat\mu_s=0$, and uniqueness of
Fourier transforms gives $\mu_s=0$. Thus, $g_s$ is constant almost everywhere and, by continuity,
everywhere. Since $K_sg_s=0$ and $k_s$ is a probability density,
this constant is zero.
The target is consequently identifiable at every population
distribution in the weak closure of the assessment.
The argument of Theorem~\ref{thm:radius} applies to this compact
subclass and establishes uniform learnability.

\section{Full Proof of Lemma \ref{lem:arithmetic}}\label{app-b}
Equation~\eqref{eq:mellin} follows directly from the classical
integral representation of the Riemann zeta function
\citep[Equation~25.5.4]{dlmf}, with the value at $z=1$
obtained by continuity. Changing variables $x=e^y$ gives~\eqref{eq:multiplier}. The gamma function has no zeros and, for $s\in I$,
$|1-2^{1-s+it}|\ge2^{1-s}-1>0$.
Thus, the real zeros of $m_s$ correspond exactly to zeros of
$\zeta$ on the line $\Re z=s$. By the equivalent formulation
of RH discussed in Section \ref{enough}, namely the
absence of zeros of $\zeta$ in the region $1/2<\Re z<1$,
we have $B=\emptyset$ if and only if RH holds.
Dominated convergence for $x^sf(x)$ proves $L^1$ continuity, including its positive normaliser.

The function $a\mapsto K_su(a)=\int_\R u(x)k_s(x-a) \text{ d}x$ extends holomorphically to the region $|\Im a|<\pi/2$, where $\Im a$ denotes the imaginary part of $a$. For $a$ in any compact subset of the region $|\Im a|<\pi/2$,
the integrand is bounded in absolute value by $Ce^{(1+s)x}$
as $x\to-\infty$ and by $Ce^{(1+s)x-c_0e^x}$ as $x\to+\infty$,
for suitable constants $C,c_0>0$; the denominator has no zeros there. Holomorphic integration justifies the extension, and the identity
theorem ensures that if $K_su$ vanishes almost everywhere on $J$,
then it vanishes on the whole of $\R$.\footnote{Analytic continuation for conditional completeness has earlier statistical uses \citep{dhaultfoeuille2011}.}

For the remaining completeness claim, take a Schwartz function
$\psi$ whose Fourier transform is smooth, compactly supported
and avoids the zeros of $m_s$. Since $U_s=\log Z_s$ has finite absolute moments of every
order, its Fourier transform $m_s$ is smooth. The inverse transform $v$ of $\widehat\psi/m_s$ is a Schwartz function and $k_s*v=\psi$. Absolute Fubini gives
 $\int u(x)\psi(x) \text{ d}x=\int v(a)K_su(a) \text{ d}a=0$. 
If $m_s$ has no real zero, such tests are dense in $L^1$, using smooth approximation followed by a Schwartz approximate identity, with compact Fourier support. Since $u$ is bounded, density in $L^1$ implies that
$u=0$ almost everywhere; this argument is closely related to classical results on the
completeness of location families
\citep{wiener1932,isenbeck1992}.

The zeros of $\zeta$ are isolated. Moreover, since
$(z-1)\zeta(z)\to1$ as $z\to1$, no sequence of zeros
can accumulate at $1$. Consequently, for every $L>0$,
there are only finitely many zeros in the region
$1/2\le\Re z\le1$, $|\Im z|\le L$.
This establishes the countability of $B$ and the finiteness
assertion in (iii). The cosine assertion follows directly
by taking real parts in the characteristic function identity.\hfill $\square$

The proof of Lemma~\ref{lem:arithmetic} also establishes a fact that we will need later. If a bounded function $u$ satisfies $K_su=0$, then $\int_\R u(x)\psi(x)\text{d}x=0$ for every Schwartz function $\psi$ whose Fourier transform is compactly supported in a region where $m_s$ does not vanish; no uniform bound on $1/m_s$ is required.

\section{Full Proof of Theorem \ref{thm:rh}}\label{app-d}

Equality of the distributions of the observations at $\nu$
implies that $K_s(q_{1,s}-q_{0,s})=0$ almost everywhere
on $J$, for $\nu$-almost every $s$.
By Lemma~\ref{lem:arithmetic} and continuity of the response
functions, the latter agree at every such $s\notin B$.
Every atomless population distribution assigns zero probability
to the countable set $B$, so the target probability is identifiable.
Theorem~\ref{thm:radius} gives a common estimator sequence
satisfying~\eqref{eq:individual}.
If RH holds, $B$ is empty and the target probability is identifiable
at every population distribution in $\K_0$.
Lemma~\ref{lem:closure} and Theorem~\ref{thm:radius}
then give uniform consistency.

Conversely, suppose that $b+i\gamma$ is a zero of $\zeta$
with $b\in I$. Put $p=1-|b-c|/d$.
For $b\ne c$, consider 
 $\nu_*=(1-p)\delta_c+p\delta_b$. 
This distribution belongs to $\K_0$, since we can select
$b$ whenever it belongs to the random interval, and $c$ otherwise.
Set
\[
 g(s,x)=\frac{|s-c|}{1+|\gamma|}\cos(\gamma x),
 \qquad q_\pm=(1\pm g)/2.
\]
The amplitude of $g$ is at most $d$, and its Lipschitz
constants in $s$ and $x$ are at most $1$;
hence $q_\pm\in\Q$.
At $s=c$, the two response functions coincide, whereas at
$s=b$, Lemma~\ref{lem:arithmetic} ensures that
$K_bg(b,\cdot)=0$.
Consequently, the two response functions give rise to the
same distribution of observations under $\nu_*$, but
the difference between their target probabilities is
\[
 \frac{p|b-c|}{1+|\gamma|}e^{-\tau^2\gamma^2/2}>0.
\]
If $b=c$, use $\nu_*=\delta_c$ and
$g(s,x)=\cos(\gamma x)/(1+|\gamma|)$ instead.
Again, the difference between the target probabilities is positive.
Thus $\Delta(\K_0)>0$.

As in the proof of the lower bound in Theorem~\ref{thm:radius},
we can approximate $\nu_*$ by distributions in $\M_{\rm ac}$
so that, as the sample size grows, the distributions of the
two samples become arbitrarily close in total variation,
while the difference between their target probabilities
remains bounded away from zero.
No estimation procedure can therefore be uniformly consistent
over $\M_{\rm ac}\times\Q$. \hfill $\square$

\section{Full Proof of Theorem \ref{thm:support}}\label{app-c}

Fix $\nu\in\K$ and two response functions $q_0,q_1\in\Q$
such that $P_{\nu,q_0}=P_{\nu,q_1}$.
Let $g_s=q_{1,s}-q_{0,s}$ and $F=\supp\nu$.
By~\eqref{eq:tv}, the nonnegative continuous function $\ell$
integrates to zero with respect to $\nu$, and hence vanishes
throughout $F$. Since $H$ is uniform on $J$,
Lemma~\ref{lem:arithmetic}(ii) implies that $K_sg_s=0$
on $\R$ for every $s\in F$.

Suppose that $s_*$ is an accumulation point of $F$,
and choose a sequence of distinct points $s_j\in F$
converging to $s_*$. Fix a Schwartz function $\psi$
whose Fourier transform is smooth and compactly supported.
By Lemma~\ref{lem:arithmetic}(iii), there are only finitely
many values of $s\in I$ for which $m_s$ has a zero
in the support of $\widehat\psi$.
For all sufficiently large $j$, therefore,
$m_{s_j}$ does not vanish on this support.
By the argument following the proof of
Lemma~\ref{lem:arithmetic}, we have
$\int_\R g_{s_j}(x)\psi(x)\text{ d}x=0$.
Continuity of the response functions and dominated convergence
then give $\int_\R g_{s_*}(x)\psi(x)\text{ d}x=0$.
Since such test functions are dense in $L^1(\R)$,
we obtain $g_{s_*}=0$ almost everywhere, and continuity
of $g_{s_*}$ makes this equality pointwise.

At isolated points of $F$ not belonging to $B$,
Lemma~\ref{lem:arithmetic}(ii) gives the same conclusion.
Thus, if no distribution in $\K$ has an isolated point
of its support belonging to $B$, observationally
indistinguishable response functions yield the same target
probability for every $\nu\in\K$.
Consequently, $\Delta(\K)=0$, and
Theorem~\ref{thm:radius} establishes uniform learnability.

Conversely, suppose that there exists $\nu\in\K$
with an isolated point $b\in F$ belonging to $B$.
Choose $\gamma$ such that $m_b(\gamma)=0$ and $\eta>0$
such that $F\cap(b-2\eta,b+2\eta)=\{b\}$.
Define 
 $\phi(s)=\max\{0,1-|s-b|/\eta\}$, 
and set
 $g(s,x)=C\phi(s)\cos(\gamma x)$, $q_\pm=(1\pm g)/2$, 
where $C>0$ is sufficiently small for $q_\pm\in\Q$.
For instance, take
$C\le\min\{1,\eta,(1+|\gamma|)^{-1}\}$.
The two response functions coincide at every
$s\in F\setminus\{b\}$, while at $s=b$ we have
$K_bg(b,\cdot)=0$ by Lemma~\ref{lem:arithmetic}(iii).
They therefore give rise to the same distribution
of the observations under $\nu$.
Since an isolated point of the support has positive
probability, their target probabilities differ by 
 $\nu(\{b\})C e^{-\tau^2\gamma^2/2}>0$. 
Consequently, $\Delta(\K)>0$, and
Theorem~\ref{thm:radius} completes the proof. \hfill $\square$

\section{Scope and Reproduction of the Formal Verification}
\label{app:verification}

\paragraph{Results covered}
The main equivalence, Theorem~\ref{thm:rh}, and its principal
supporting results have been formally verified in Lean.
These supporting results are Lemma~\ref{lem:closure},
Theorem~\ref{thm:support}, and the specialisation of
Theorem~\ref{thm:radius} to the family of error densities
defined in~\eqref{eq:kernel}.
The formalisation uses Mathlib's standard formulation of RH
and explicitly defines the distributions of the observations,
the estimators, the target probabilities and the expected
absolute errors.

The general formulation of Theorem~\ref{thm:radius}, allowing
other error densities satisfying its continuity assumption,
is established by the mathematical proof in
Appendix~\ref{appendix-a}.
The argument for monotone response functions in
Appendix~\ref{app:monotonicity} is likewise not included in
the formal verification. The verification concerns our
equivalence with RH and its supporting results.

\paragraph{Verification materials}
The development uses Lean 4.19.0 and a fixed revision of
Mathlib. The recorded verification of the original release
covers all 71 project modules. An audit of the dependencies
of its 640 theorem declarations reports only the standard
axioms \texttt{propext}, \texttt{Classical.choice} and
\texttt{Quot.sound}. No additional mathematical axioms or
proof placeholders are used.

The accompanying archive
\texttt{RH\_IP\_Lean\_Certification.zip}
contains the complete Pooled v5 Lean development.
The accompanying verification directory provides the
compilation reports, dependency audits, source inventory and
instructions for reproducing the checks.
Its \texttt{README.md} specifies the correspondence between
the manuscript and the formal development, and
\texttt{fresh/REPLAY.md} describes the independent replay and
the additional correspondence and dependency checks.

\end{document}